\documentclass[12pt]{amsart}
\usepackage{amssymb,bbold}
\usepackage[all]{xy}

\theoremstyle{plain}
\newtheorem{theorem}{Theorem}

\newtheorem{lemma}[theorem]{Lemma}

\theoremstyle{definition}

\renewcommand{\le}{\leqslant}

\begin{document}
\baselineskip 18pt

\title[Joint Continuity of Fremlin Tensor Products]
      {Joint Continuity of Fremlin Tensor Products with Respect to Unbounded Topologies}
\author[O.~Zabeti]{Omid Zabeti}
\address[O.~Zabeti]
  {Department of Mathematics, Faculty of Mathematics, Statistics, and Computer Science,
   University of Sistan and Baluchestan, Zahedan,
   P.O. Box 98135-674, Iran}
\email{o.zabeti@gmail.com}
\email{zabeti@math.usb.ac.ir}

\begin{abstract}
Let $E$ and $F$ be locally solid vector lattices. Recently, a
locally solid topology $\tau_{E\overline{\otimes}F}$ was introduced
on their Fremlin tensor product $E\overline{\otimes}F$. In this
note, using a key inequality for the Fremlin tensor product
established in \cite{Z:27}, we prove that the canonical bilinear map
\[
\otimes:(E,u\tau_1)\times(F,u\tau_2)
\longrightarrow
(E\overline{\otimes}F,u\tau_{E\overline{\otimes}F})
\]
is jointly continuous, where $\tau_1$ and $\tau_2$ are arbitrary
locally solid topologies on $E$ and $F$, respectively. This result
extends the corresponding results of \cite{Z:26} from the setting
of Banach lattices to the more general setting of locally solid
vector lattices.
\end{abstract}

\date{\today}
\maketitle

\section{Introduction}

The Fremlin tensor product of vector lattices is a fundamental
construction in the theory of ordered vector spaces. It provides
a natural framework for studying bilinear lattice operations and
plays an important role in the investigation of order structures,
convergence properties, and tensor products of Banach lattices.
In particular, it preserves several important lattice-theoretic
properties of its factor spaces and provides a useful framework
for studying their associated topologies.

When the underlying vector lattices are equipped with locally
solid topologies, a natural question arises concerning the
relationship between these topologies and the topology induced
on their Fremlin tensor product. More precisely, given two
locally solid vector lattices $(E,\tau_1)$ and $(F,\tau_2)$, it is
natural to investigate whether one can equip
$E\overline{\otimes}F$ with a locally solid topology that reflects
the topological structures of both factor spaces. In particular,
one is interested in the continuity properties of the canonical
bilinear map
\[
\otimes:E\times F\longrightarrow E\overline{\otimes}F,
\qquad
(x,y)\longmapsto x\otimes y.
\]

Recently, a locally solid topology
$\tau_{E\overline{\otimes}F}$ on the Fremlin tensor product
$E\overline{\otimes}F$ was introduced. A key ingredient in the
study of this topology is an inequality for the Fremlin tensor
product established in \cite{Z:27}. This inequality provides an
effective estimate for certain lattice operations in the tensor
product in terms of corresponding lattice operations in the
factor spaces.

The purpose of this note is to investigate the compatibility of
the unbounded topologies associated with $\tau_1$, $\tau_2$, and
$\tau_{E\overline{\otimes}F}$. Our main result establishes that
the canonical bilinear map
\[
\otimes:
(E,u\tau_1)\times(F,u\tau_2)
\longrightarrow
(E\overline{\otimes}F,u\tau_{E\overline{\otimes}F})
\]
is jointly continuous. Equivalently, we prove that whenever
\[
x_\alpha\xrightarrow{u\tau_1}x
\quad\text{and}\quad
y_\beta\xrightarrow{u\tau_2}y,
\]
we have
\[
x_\alpha\otimes y_\beta
\xrightarrow{u\tau_{E\overline{\otimes}F}}
x\otimes y.
\]
The proof relies on the aforementioned inequality and extends
the corresponding results of \cite{Z:26} from Banach lattices to
the more general setting of locally solid vector lattices.

The remainder of this note is organized as follows. We first
recall some basic facts about unbounded topologies and related
convergence notions. We then establish an inequality for the
Fremlin tensor product and use it to prove our main continuity
result.

\section{Preliminaries}

Assume that $(E,\tau)$ is a locally solid vector lattice. A net
$(x_\alpha)$ in $E$ is said to converge unboundedly with respect
to $\tau$ to $x\in E$, or to be $u\tau$-convergent to $x$, if
\[
|x_\alpha-x|\wedge u\xrightarrow{\tau}0
\quad\text{for every }u\in E_+.
\]
Taylor introduced this notion in \cite{Tay:19} and investigated
several of its properties. In particular, he showed that
$u\tau$-convergence is induced by a locally solid topology,
called the unbounded $\tau$-topology and denoted by $u\tau$.
Thus, $E$, equipped with $u\tau$, is also a locally solid vector
lattice.

More precisely, suppose that $\tau$ has a base of solid zero neighborhoods $\{U_i\}_{i\in I}$. For each $i\in I$ and each $u\in E_+$, define
\[
U_{i,u}=\{x\in E: |x|\wedge u\in U_i\}.
\]
Then the collection
\[
\{U_{i,u}:i\in I,\ u\in E_+\}
\]
forms a base of solid zero neighborhoods for the unbounded $\tau$-topology on $E$. We refer the reader to \cite[Theorem 2.3]{Tay:19} for further details.

Two particularly important examples of unbounded topologies are the unbounded norm topology ($un$-topology) and the unbounded absolutely weak topology ($uaw$-topology). For completeness, we briefly recall their definitions.

Assume that $E$ is a Banach lattice. The net $(x_{\alpha})$ is said to be \emph{unbounded norm convergent}, or \emph{$un$-convergent}, to $x\in E$ if
\[
\bigl\|\,|x_{\alpha}-x|\wedge u\,\bigr\| \longrightarrow 0
\quad \text{for every } u\in E_{+}.
\]

Furthermore, $(x_{\alpha})$ is said to be \emph{unbounded absolutely weakly convergent}, or \emph{$uaw$-convergent}, to $x\in E$, denoted by
\[
x_{\alpha}\xrightarrow{uaw}x,
\]
if
\[
|x_{\alpha}-x|\wedge u \xrightarrow{w} 0
\quad \text{for every } u\in E_{+}.
\]
In other words, for every $u\in E_{+}$, the net
\[
\bigl(|x_{\alpha}-x|\wedge u\bigr)
\]
is weakly null.

For further details on unbounded convergence and related notions,
we refer to \cite{Den:17, GTX:17, KMT, Z:18}.

It is known that the unbounded norm topology and the unbounded
absolutely weak topology on a Banach lattice are locally solid,
but neither is locally convex in general; see
\cite[Theorem 5.2]{KMT}.

\section{Main Results}

We recall the following lemma from \cite[Lemma 1]{Z:27},
which provides a useful inequality for the Fremlin tensor product.  
\begin{lemma}\label{new1}
Let $E$ and $F$ be vector lattices. For any $x, a \in E_+$ and $y, b \in F_+$, the following inequality holds in the Fremlin tensor product $E \overline{\otimes}F$:
\begin{equation}
(x \otimes y) \wedge (a \otimes b) \le (x \wedge a) \otimes b + a \otimes (y \wedge b)
\end{equation}
\end{lemma}

\begin{theorem}\label{tau}
Suppose that $(E,\tau_1)$ and $(F,\tau_2)$ are locally solid
vector lattices. Equip the Fremlin tensor product
$E\overline{\otimes}F$ with the topology
$\tau_{E\overline{\otimes}F}$.
If $x_{\alpha}\xrightarrow{u\tau_1}x$ in $E$ and
$y_{\beta}\xrightarrow{u\tau_2}y$ in $F$, then
\[
x_{\alpha}\otimes y_{\beta}
\xrightarrow{u\tau_{E\overline{\otimes}F}}
x\otimes y
\quad \text{in } E\overline{\otimes}F.
\]
\end{theorem}

\begin{proof}
It suffices to show that
\[
\left|x_{\alpha}\otimes y_{\beta}-x\otimes y\right|
\wedge w
\xrightarrow{\tau_{E\overline{\otimes}F}}0
\]
for every $w\in(E\overline{\otimes}F)_+$.

Let $w\in(E\overline{\otimes}F)_+$ be arbitrary.
By \cite[1A(d)]{Fremlin:74}, there exist
$x_0\in E_+$ and $y_0\in F_+$ such that
\[
w\leq x_0\otimes y_0.
\]
Using Lemma~\ref{new1}, we obtain
\begin{align*}
&\left|x_{\alpha}\otimes y_{\beta}-x\otimes y\right|
\wedge w\\
&\leq
\left|x_{\alpha}\otimes y_{\beta}-x\otimes y\right|
\wedge(x_0\otimes y_0)\\
&=
\left|x_{\alpha}\otimes(y_{\beta}-y)
+(x_{\alpha}-x)\otimes y\right|
\wedge(x_0\otimes y_0)\\
&\leq
\left(|x_{\alpha}|\otimes|y_{\beta}-y|\right)
\wedge(x_0\otimes y_0)\\
&\quad+
\left(|x_{\alpha}-x|\otimes|y|\right)
\wedge(x_0\otimes y_0)\\
&\leq
\left(|x_{\alpha}-x|\otimes|y_{\beta}-y|\right)
\wedge(x_0\otimes y_0)\\
&\quad+
\left(|x|\otimes|y_{\beta}-y|\right)
\wedge(x_0\otimes y_0)\\
&\quad+
\left(|x_{\alpha}-x|\otimes|y|\right)
\wedge(x_0\otimes y_0)\\
&\leq
(|x_{\alpha}-x|\wedge x_0)\otimes y_0\\
&\quad+
x_0\otimes(|y_{\beta}-y|\wedge y_0)\\
&\quad+
(|x|\vee x_0)\otimes(|y_{\beta}-y|\wedge y_0)\\
&\quad+
(|x_{\alpha}-x|\wedge x_0)\otimes(|y|\vee y_0).
\end{align*}

Let
\[
W=\operatorname{Sol}(U\otimes V)
\]
be an arbitrary zero-neighborhood in
$\tau_{E\overline{\otimes}F}$, where $U$ and $V$ are
zero-neighborhoods in $E$ and $F$, respectively.
By the definition of the topology
$\tau_{E\overline{\otimes}F}$, we can choose solid
zero-neighborhoods $U_1$ and $V_1$ in $E$ and $F$,
respectively, such that
\[
W_1=\operatorname{Sol}(U_1\otimes V_1)
\]
satisfies
\[
W_1+W_1+W_1+W_1\subseteq W.
\]

Since $|x|\vee x_0\in E_+$ and
$|y|\vee y_0\in F_+$, and since $U_1$ and $V_1$
are absorbing, there exists $n\in\mathbb N$ such that
\[
|x|\vee x_0\in nU_1
\qquad\text{and}\qquad
|y|\vee y_0\in nV_1.
\]
Moreover, by the continuity of scalar multiplication,
we can choose solid zero-neighborhoods $U_0$ and $V_0$
in $E$ and $F$, respectively, such that
\[
nU_0\subseteq U_1
\qquad\text{and}\qquad
nV_0\subseteq V_1.
\]

Since $x_{\alpha}\xrightarrow{u\tau_1}x$ and
$y_{\beta}\xrightarrow{u\tau_2}y$, there exist indices
$\alpha_0$ and $\beta_0$ such that
\[
|x_{\alpha}-x|\wedge x_0\in U_0
\quad\text{for all }\alpha\geq\alpha_0,
\]
and
\[
|y_{\beta}-y|\wedge y_0\in V_0
\quad\text{for all }\beta\geq\beta_0.
\]

Consequently, for every $\alpha\geq\alpha_0$ and
$\beta\geq\beta_0$, the preceding estimate yields
\begin{align*}
&\left|x_{\alpha}\otimes y_{\beta}-x\otimes y\right|
\wedge w\\
&\leq
(|x_{\alpha}-x|\wedge x_0)\otimes y_0\\
&\quad+
x_0\otimes(|y_{\beta}-y|\wedge y_0)\\
&\quad+
(|x|\vee x_0)\otimes(|y_{\beta}-y|\wedge y_0)\\
&\quad+
(|x_{\alpha}-x|\wedge x_0)\otimes(|y|\vee y_0)\\
&\in
(U_0\otimes nV_1)
+(nU_1\otimes V_0)\\
&\quad+
(nU_1\otimes V_0)
+(U_0\otimes nV_1)\\
&=
(nU_0\otimes V_1)
+(U_1\otimes nV_0)\\
&\quad+
(U_1\otimes nV_0)
+(nU_0\otimes V_1)\\
&\subseteq
(U_1\otimes V_1)
+(U_1\otimes V_1)\\
&\quad+
(U_1\otimes V_1)
+(U_1\otimes V_1)\\
&\subseteq W_1+W_1+W_1+W_1
\subseteq W.
\end{align*}
Here, we have used
$nU_0\subseteq U_1$ and $nV_0\subseteq V_1$,
together with the solidity of $W_1$.

Since $W$ is an arbitrary zero-neighborhood in
$\tau_{E\overline{\otimes}F}$, it follows that
\[
\left|x_{\alpha}\otimes y_{\beta}-x\otimes y\right|
\wedge w
\xrightarrow{\tau_{E\overline{\otimes}F}}0.
\]
Therefore,
\[
x_{\alpha}\otimes y_{\beta}
\xrightarrow{u\tau_{E\overline{\otimes}F}}
x\otimes y
\quad\text{in }E\overline{\otimes}F.
\]
This completes the proof.
\end{proof}


\end{document}